\documentclass[12pt]{article}
\usepackage[T1]{fontenc}
\usepackage[utf8]{inputenc}
\usepackage{lmodern}
\usepackage{graphicx}
\usepackage{amsmath}
\usepackage{amssymb}
\usepackage{amsthm}
\usepackage{mathtools}
\usepackage{xcolor}
\usepackage{tikz-cd}
\usepackage{xurl}
\usepackage{cite}
\usepackage[hidelinks]{hyperref}
\usepackage{microtype}
\usepackage{enumitem}

\newtheorem{thm}{Theorem}[section]
\newtheorem{prop}[thm]{Proposition}
\newtheorem{lem}[thm]{Lemma}
\newtheorem{cor}[thm]{Corollary}

\theoremstyle{definition}
\newtheorem{rem}[thm]{Remark}
\newtheorem{ex}[thm]{Example}

\newcommand{\bN}{\mathbb{N}}
\newcommand{\bC}{\mathbb{C}}

\newcommand{\bR}{\mathbb{R}}

\newcommand{\cS}{\mathcal{S}}

\newcommand{\cF}{\mathcal{F}}
\newcommand{\cC}{\mathcal{C}}
\newcommand{\cD}{\mathcal{D}}

\newcommand{\cL}{\mathcal{L}}
\newcommand{\cT}{\mathcal{T}}
\newcommand{\cK}{\mathcal{K}}
\newcommand{\cV}{\mathcal{V}}
\newcommand{\cH}{\mathcal{H}}

\newcommand{\tr}{\operatorname{tr}}

\renewcommand{\Im}{\operatorname{Im}}
\renewcommand{\Re}{\operatorname{Re}}
\newcommand{\ran}{\operatorname{ran}}

\title{Dilation operators on the Fock space:\\
a quantum harmonic analysis approach}
\author{Miguel A. Rodriguez-Rodriguez}
\date{December 2026}

\begin{document}

\maketitle

\begin{abstract}
We study the unitary dilation operators on the Fock space $F^2(\bC)$
obtained via the Bargmann transform. Using quantum harmonic analysis,
we show that the Toeplitz algebra is invariant under dilations.
For a fixed $r>0$, $r\ne1$, we show that
$\delta_r(T_a)=T_{\delta_r(a)}$ if and only if the polynomially bounded
symbol $a$ satisfies the wave equation
$\partial_x^2a-r^{-2}\partial_y^2a=0$ in the distributional sense.
For bounded symbols $a$, we also give a necessary and sufficient
condition for $\delta_r(T_a)$ to admit a bounded Toeplitz symbol.
Finally, we show that the intersection of the Toeplitz algebra with
the algebra of dilation-continuous operators is the largest
translation-invariant subspace of the latter and study the relation between the two algebras.
\end{abstract}

\noindent\textit{Mathematics Subject Classification (2020).}
Primary 47B35. Secondary 47B32, 47B90.

\medskip
\noindent\textit{Keywords.} Fock space, dilation operators, Toeplitz operators,
Bargmann transform, quantum harmonic analysis.

\section{Introduction}

The Fock space $F^2(\bC)$ is one of the most extensively studied
reproducing kernel Hilbert spaces of entire functions, with applications
in several branches of mathematics and physics, ranging from quantum
mechanics to machine learning
\cite{Bargmann1961,BergerCoburn1986,AlpayEtAl2022}.
Among the operators acting on this space, Toeplitz operators and the
operator algebras generated by them have attracted considerable attention
over the past few decades. For a general account of the theory of Fock
spaces and some recent developments concerning the Fock--Toeplitz
algebra, we refer the reader to
\cite{Zhu2012,Hagger,Fulsche2020,BauerFulscheRodriguez}.

As is well known, the Fock space is unitarily equivalent to the usual
Lebesgue space $L^2(\bR)$ by means of the Bargmann transform
\cite{Bargmann1961}. Several operators and constructions on
$L^2(\bR)$ admit interesting counterparts on $F^2(\bC)$.
For instance, translations and modulations give rise to Weyl operators,
whereas the Fourier transform takes the particularly simple form of a
composition operator induced by a rotation. A systematic treatment of
these and other examples can be found in \cite{Zhu2019}.

The situation is somewhat different for the unitary dilation operators
on $L^2(\bR)$, given by
\[
(D_rf)(x)=\sqrt{r}\,f(rx),\qquad r>0.
\]
Despite the simplicity of their definition, the corresponding operators
on the Fock space,
\[
D_r^F=BD_rB^*,
\]
where $B$ denotes the Bargmann transform, have a rather complicated
integral representation \cite{Zhu2019,DongZhu2024}. This makes it
difficult to study their action on specific functions and their
interaction with other classes of operators directly from their
integral kernels.

The purpose of the present work is to shed some light on the properties
of dilation operators on the Fock space, with particular emphasis on
their interaction with Toeplitz operators. To this end, we use the
framework of quantum harmonic analysis (QHA), originally developed by
Werner in \cite{Werner1984} and subsequently adapted to the setting of
Fock spaces by Fulsche in \cite{Fulsche2020}. This approach has proved
particularly useful in the study of translation-invariant spaces of
operators and Toeplitz algebras on the Fock space
\cite{Fulsche2020,FulscheRodriguez,BauerFulscheRodriguez}.

One of the main observations underlying our approach is that, despite
the rather complicated integral representation of $D_r^F$, its action
by conjugation on Weyl operators takes the particularly simple form
\[
D_r^FW_zD_{1/r}^F=W_{\tau_r(z)},
\qquad
\tau_r(z)=\frac{\Re(z)}{r}+ir\Im(z).
\]
The fact that $\tau_r$ is a real-linear symplectic transformation
allows us to study dilations within the framework of QHA. We denote
the corresponding dilation actions on operators and functions by
\[
\delta_r(A)=D_r^FAD_{1/r}^F,\qquad
\delta_r(a)=a\circ\tau_{1/r}.
\]

We show that the Toeplitz algebra generated by Toeplitz operators
with bounded symbols is invariant under dilations. It is therefore
natural to ask whether the dilation of a Toeplitz operator is itself
a Toeplitz operator. Motivated by the analogous covariance relation
for translations, we first investigate when
$\delta_r(T_a)=T_{\delta_r(a)}$. Interestingly enough, for a fixed
$r\ne1$, this question turns out to be equivalent, under suitable
assumptions on the symbol $a$, to determining whether $a$ satisfies
the wave equation
\[
\frac{\partial^2a}{\partial x^2}
-\frac{1}{r^2}\frac{\partial^2a}{\partial y^2}=0.
\]
More generally, we obtain a necessary and sufficient condition for
$\delta_r(T_a)$ to admit a bounded Toeplitz symbol and illustrate
this criterion by considering Gaussian symbols.

Finally, motivated by the characterization of the Toeplitz algebra
$\cC_\alpha$ in terms of norm continuity under translations
\cite{Fulsche2020} and the recent work on rotationally continuous operators \cite{Fulsche2026}, we study the $C^*$-algebra $\cC_\delta$ of
bounded operators whose dilation orbits are norm continuous.
We show that neither of the algebras $\cC_\delta$ and $\cC_\alpha$ is contained in the other and that
their intersection is the largest translation-invariant subspace
contained in $\cC_\delta$. Moreover, we identify the corresponding
space of functions in the sense of the correspondence theorem of
quantum harmonic analysis.

The paper is organized as follows. In
Section~\ref{sec:Fock-space-QHA}, we recall some basic definitions and
results concerning the Fock space and introduce the necessary tools
from quantum harmonic analysis. In
Section~\ref{sec:dilations-in-Fock}, we study dilation operators via the
Bargmann transform and establish their relations with Weyl operators,
convolutions and Fourier transforms.

Section~\ref{sec:Toeplitz} is devoted to the interaction between
dilations and Toeplitz operators. Our main results in this section are
Theorems~\ref{thm:characterizacion-delta(Ta)=Tdelta(a)}
and~\ref{thm:delta(T_a)=T_b}, which address the two questions concerning
Toeplitz symbols described above.

Finally, in Section~\ref{sec:continuity-spaces}, we study
dilation-continuous operators and their relation to
translation-continuous operators. We provide several examples,
including examples arising from horizontal and vertical operators on
the Fock space. The main results of this section are summarized in
Theorem~\ref{thm:relations-Calpha-Cdelta}.

\section{The Fock space \texorpdfstring{$F^2(\bC)$}{F²(C)} and QHA}
\label{sec:Fock-space-QHA}

Let $F^2(\bC)$ denote the Fock space of all entire functions that are
square integrable with respect to the Gaussian measure
\[
d\mu(z)=\frac{1}{\pi}e^{-|z|^2}\,dA(z),
\]
where $dA$ denotes Lebesgue measure on $\bC$.

Our results can be readily adapted to the weighted Fock spaces
$F^2_t(\bC)$, $t>0$, consisting of all entire functions that are
square integrable with respect to the measure
\[
d\mu_t(z)=\frac{1}{\pi t}e^{-|z|^2/t}\,dA(z).
\]
For simplicity, however, we restrict ourselves to the case $t=1$.

The space $F^2(\bC)$ is a reproducing kernel Hilbert space with kernel
\[
K(z,w)=e^{z\overline{w}},\qquad z,w\in\bC.
\]
For each $w\in\bC$, we write $K_w=K(\cdot,w)$.
We will also use the normalized reproducing kernels
\[
k_w(z)=e^{z\overline{w}-\frac{|w|^2}{2}},\qquad z,w\in\bC.
\]
The Fock space $F^2(\bC)$ is naturally embedded as a closed subspace of $L^2(\bC,\mu)$. We denote by $P\colon L^2(\bC,\mu)\to F^2(\bC)$ the corresponding orthogonal projection, called the Bargmann projection.

Throughout the paper we will denote by $\cL(F^2(\bC))$ the space of bounded operators on $F^2(\bC)$, by $\cK(F^2(\bC))$ the space of compact operators and by $\cT^1(F^2(\bC))$ the space of trace-class operators. Given $f,g\in F^2(\bC)$, we denote by $f\otimes g$ the rank-one operator $(f\otimes g)h=\langle h,g\rangle f$.

One of the most useful tools in operator theory on the Fock space is the \emph{Berezin transform}. Given $A\in \cL(F^2(\bC))$, we define its Berezin transform $\widetilde{A}$ as the function
\[
\widetilde{A}(z)=\langle Ak_z,k_z\rangle,\qquad z\in\bC.
\]
The Berezin transform is an injective map from $\cL(F^2(\bC))$ into the space of bounded continuous functions on $\bC$ \cite{Zhu2012}.

For $w\in\bC$, we define the Weyl operator $W_w$ by
\[
(W_wf)(z)=k_w(z)f(z-w)=e^{z\overline{w}-\frac{|w|^2}{2}}f(z-w).
\]
A direct computation gives
\[
W_aW_b=e^{-i\Im(a\overline{b})}W_{a+b},\qquad a,b\in\bC.
\]
Moreover, one has
\[
(W_ak_b)(z)=e^{-i\Im(a\overline{b})}k_{a+b}(z).
\]
In particular,
\[
W_a(1)=k_a.
\]
We recall some basic notions of quantum harmonic analysis (QHA) from \cite{Werner1984,Fulsche2020,FulscheRodriguez}. For simplicity, we will write $dz=dA(z)$ for the Lebesgue measure on $\bC$.
For $z\in\bC$, a function $f$ on $\bC$, and an operator $A\in\cL(F^2(\bC))$, we define translations by
\[
\alpha_z(f)(w)=f(w-z),\qquad \alpha_z(A)=W_zAW_{-z}.
\]
The convolution of $f$ and $A$ is given by
\[
f*A=\int_{\bC}f(z)\alpha_z(A)\,dz,
\]
whenever the integral exists in the weak sense or as a Bochner integral. For example, if $f\in L^1(\bC)$ and $A\in\cT^1(F^2(\bC))$, the integral converges in trace norm.

For $A,B\in\cL(F^2(\bC))$, at least one of which is trace class, we define
\[
(A*B)(z)=\tr(A\alpha_z(\beta(B))),
\]
where $\beta(B)=UBU$ and $U$ is the parity operator, $(Ug)(z)=g(-z)$.

The Berezin transform can be written as a convolution. Indeed, if $A\in\cL(F^2(\bC))$, then
\[
\widetilde{A}=(1\otimes 1)*A.
\]

For $f\in L^1(\bC)$, we define the symplectic Fourier transform by
\[
\cF_\sigma(f)(\xi)=\frac{1}{\pi}\int_{\bC}e^{i\sigma(z,\xi)}f(z)\,dz,\qquad \xi\in\bC,
\]
where
\[
\sigma(z,w)=2\Im(z\overline{w}).
\]
Note that, for $f\in\cS(\bC)$, this convention gives
\begin{align}
\cF_\sigma(\partial_x(f))(\xi)&=2i\Im(\xi)\cF_\sigma(f)(\xi),\nonumber\\
\label{eq:Fourier-derivations}
\cF_\sigma(\partial_y(f))(\xi)&=-2i\Re(\xi)\cF_\sigma(f)(\xi). 
\end{align}
Similarly, for $A\in\cT^1(F^2(\bC))$, we define the Fourier--Weyl transform by
\[
\cF_W(A)(\xi)=\tr(AW_\xi),\qquad\xi\in\bC.
\]
An important example is given by
\[
\cF_W(1\otimes 1)(z)=\tr((1\otimes 1) W_z)
=\tr(1\otimes W_{-z}(1))
=
e^{-|z|^2/2}.
\]

The Fourier--Weyl transform is injective and satisfies an analogue of the
Riemann--Lebesgue lemma. For $f\in L^1(\bC)$ and $A,B\in\cT^1(F^2(\bC))$, the convolution theorem reads
\[
\cF_W(f*A)=\pi\cF_\sigma(f)\cF_W(A),
\]
\[
\cF_\sigma(A*B)=\cF_W(A)\cF_W(B).
\]

As in the case of functions, one can extend Fourier transforms and convolutions to operator distributions. To this end, we recall the notion of Schwartz elements and Schwartz operators.

We denote by $\cS(F^2(\bC))$ the set of all elements $f\in F^2(\bC)$ whose inverse Bargmann transform $B^*f$ is a Schwartz function on $\bR$. The elements of $\cS(F^2(\bC))$ are called Schwartz elements (see \cite{BauerLuijkStottmeisterWerner2023}). In particular, all polynomials and reproducing kernels belong to $\cS(F^2(\bC))$.

The operator counterpart is the space $\cS(\cL(F^2(\bC)))$ of all operators $A\in\cL(F^2(\bC))$ such that $\ran(A),\ran(A^*)\subset \cS(F^2(\bC))$. These operators will be called Schwartz operators. One can see that
\[
\cS(\cL(F^2(\bC)))=B\cS(\cL(L^2(\bR)))B^*,
\]
where $\cS(\cL(L^2(\bR)))$ denotes the Schwartz operators acting on $L^2(\bR)$, as defined in \cite{KeylKiukasWerner}. We mention that $\cS(\cL(F^2(\bC)))$ is contained in every Schatten class. Moreover, $f\otimes g\in \cS(\cL(F^2(\bC)))$ for $f,g\in \cS(F^2(\bC))$.

The space $\cS(\cL(F^2(\bC)))$ is a Fréchet space whose dual $\cS'(\cL(F^2(\bC)))$ is the space of tempered operator distributions. In particular, every operator $A\in \cL(F^2(\bC))$ defines a tempered operator distribution through the usual trace duality:
\[
\cS(\cL(F^2(\bC)))\ni T\mapsto \tr(AT).
\]
We will also make use of the usual Schwartz functions $\cS(\bC)$ and tempered distributions $\cS'(\bC)$.

The Fourier--Weyl transform and the convolution operations extend by duality to tempered operator distributions. The convolution theorems remain valid in the distributional sense when one factor is a Schwartz function or a Schwartz operator and the other is tempered. Moreover, the Fourier--Weyl transform gives rise to the isomorphisms
\[
\cF_W\colon \cS(\cL(F^2(\bC)))\to \cS(\bC),
\]
\[
\cF_W\colon \cS'(\cL(F^2(\bC)))\to \cS'(\bC).
\]
In general, the transform of a bounded operator is a tempered distribution that need not be represented by a function.

\section{Dilations via the Bargmann transform}
\label{sec:dilations-in-Fock}

Let $B\colon L^2(\bR)\to F^2(\bC)$ denote the \emph{Bargmann transform},
defined by
\[
(Bf)(z)=
\left(\frac{2}{\pi}\right)^{1/4}\int_{\bR}f(x)e^{2xz-x^2-z^2/2}\,dx.
\]
The Bargmann transform is unitary \cite{Zhu2012,Zhu2019}.

For $a,b\in\bR$, we define the \emph{translation} and \emph{modulation}
operators on $L^2(\bR)$ by
\[
(T_af)(x)=f(x-a),\qquad (M_bf)(x)=e^{2\pi ibx}f(x),
\]
respectively. With these conventions, the identities in \cite{Zhu2019} give
\begin{equation}
    \label{eq:Weyl-Bargmann-picture}
    B(M_{-b/\pi}T_a)B^{-1}=e^{-iab}W_{a+ib}.
\end{equation}
For $a\ne a'$ and $b\ne b'$, we have $\|T_a-T_{a'}\|=\|M_b-M_{b'}\|=2$. Likewise, $\|W_z-W_w\|=2$ whenever $z\ne w$.

For $r>0$, let $D_r\colon L^2(\bR)\to L^2(\bR)$ denote the dilation
operator given by
\[
(D_rf)(x)=\sqrt{r}\,f(rx),\qquad x\in\bR,\quad f\in L^2(\bR).
\]
A direct computation shows that $D_r$ is unitary and that
$D_r^{-1}=D_r^*=D_{1/r}$.

Via the Bargmann transform, we transport $D_r$ to the Fock space
to obtain the unitary operator
\[
D_r^F=BD_rB^*\colon F^2(\bC)\to F^2(\bC).
\]
For every $a,b\in\bR$ and $r>0$, we have
\begin{equation}
    \label{eq:dilated-trans-mod}
    D_rT_aD_{1/r}=T_{a/r},\qquad
    D_rM_bD_{1/r}=M_{br}.
\end{equation}
For each $r>0$, define the real-linear isomorphism
\[
\tau_r\colon\bC\to\bC,\qquad \tau_r(z)=\frac{\Re(z)}{r}+ir\Im(z).
\]
The map $\tau_r$ preserves the symplectic form $\sigma$ and has determinant $1$.

\begin{lem}
\label{lem:dilated-Weyl}
    Let $z\in\bC$ and $r>0$. Then
    \[
    D_r^FW_zD_{1/r}^F=W_{\tau_r(z)}.
    \]
\end{lem}
\begin{proof}
This follows from \eqref{eq:Weyl-Bargmann-picture} and
\eqref{eq:dilated-trans-mod}.
\end{proof}

To state the explicit formula for $D_r^F$ given in \cite{Zhu2019},
we first introduce some notation. For $r>0$, set
\[
\alpha(r)=\frac{1-r^2}{2(1+r^2)},\qquad
\beta(r)=\frac{2r}{1+r^2}.
\]
Note that
\[
4\alpha(r)^2+\beta(r)^2=1,\qquad
0<\beta(r)\leq 1,\qquad |\alpha(r)|<\frac{1}{2}.
\]
Then, for every $f\in F^2(\bC)$, $z\in\bC$, and $r>0$, we have
\begin{equation}
    \label{eq:formula-DrF}
(D_r^Ff)(z)=
\sqrt{\beta(r)}\,e^{\alpha(r)z^2}
\int_{\bC}f(w)e^{-\alpha(r)\overline{w}^2}
e^{\beta(r)z\overline{w}}\,d\mu(w).
\end{equation}
Since $\alpha(1/r)=-\alpha(r)$ and $\beta(1/r)=\beta(r)$, it follows that
\begin{align*}
((D_r^F)^{-1}f)(z)&=(D_{1/r}^Ff)(z)\\
&=\sqrt{\beta(r)}\,e^{-\alpha(r)z^2}
\int_{\bC}f(w)e^{\alpha(r)\overline{w}^2}
e^{\beta(r)z\overline{w}}\,d\mu(w).
\end{align*}

The integral representation of $D_r^F$ is rather complicated, so it is often difficult to compute $D_r^Ff$ explicitly. An important exception is given by the reproducing kernels, as the following lemma shows.
\begin{lem}
\label{lem:dilated-kernel}
    Let $r>0$ and $w\in\bC$. Then, for every $z\in\bC$,
    \[
    (D_r^FK_w)(z)=\sqrt{\beta(r)}\,e^{\alpha(r)(z^2-\overline{w}^2)}K_{\beta(r)w}(z).
    \]
\end{lem}
\begin{proof}
Fix $z\in\bC$ and consider the entire function
\[
h(u)=e^{-\alpha(r)u^2+\beta(r)\overline{z}u},\qquad u\in\bC.
\]
Since $|\alpha(r)|<\frac{1}{2}$, we have $h\in F^2(\bC)$.
Thus $h(w)=\langle h,K_w\rangle$, and hence
\begin{align*}
    (D^F_rK_w)(z)
    &=
    \sqrt{\beta(r)}\,e^{\alpha(r)z^2}\int_{\bC}
    e^{u\overline{w}}e^{-\alpha(r)\overline{u}^2}
    e^{\beta(r)z\overline{u}}\,d\mu(u)\\
    &=
    \sqrt{\beta(r)}\,e^{\alpha(r)z^2}
    \overline{\langle h,K_w\rangle}\\
    &=
    \sqrt{\beta(r)}\,e^{\alpha(r)z^2}\overline{h(w)}\\
    &=
    \sqrt{\beta(r)}\,e^{\alpha(r)(z^2-\overline{w}^2)}K_{\beta(r)w}(z).\qedhere
\end{align*}
\end{proof}

\begin{rem}
The preceding formula yields an alternative proof of
Lemma~\ref{lem:dilated-Weyl} entirely within the Fock space.
Indeed, for $w\in\bC$ and $x\in\bR$, we have
\[
(W_xK_w)(z)=e^{\overline{w}(z-x)}e^{xz-\frac{x^2}{2}}
=K_{w+x}(z)e^{-x\overline{w}-\frac{x^2}{2}}.
\]
Writing $\alpha=\alpha(r)$ and $\beta=\beta(r)$ for brevity,
we obtain from Lemma~\ref{lem:dilated-kernel}
\begin{align*}
    (D_r^FW_xK_w)(z)
    &=\sqrt{\beta}\,e^{\alpha(z^2-\overline{w+x}^{\,2})}
    K_{\beta(w+x)}(z)e^{-x\overline{w}-\frac{x^2}{2}}\\
    &=\sqrt{\beta}\,e^{\alpha(z^2-\overline{w}^2)}e^{\beta\overline{w}z}\\
    &\quad\times
    \exp\left(-\frac{2\alpha+1}{2}x^2+\beta xz-(2\alpha+1)x\overline{w}\right)\\
    &=\sqrt{\beta}\,e^{\alpha(z^2-\overline{w}^2)}e^{\beta\overline{w}z}\\
    &\quad\times
    \exp\left(\frac{2\alpha-1}{2r^2}x^2+
    \frac{1-2\alpha}{r}xz-\frac{\beta}{r}x\overline{w}\right)\\
    &=\sqrt{\beta}\,
    e^{\alpha((z-\frac{x}{r})^2-\overline{w}^2)}
    e^{\beta\overline{w}(z-\frac{x}{r})}e^{\frac{x}{r}z-\frac{x^2}{2r^2}}\\
    &=(W_{x/r}D_r^FK_w)(z).
\end{align*}
Since the linear span of the reproducing kernels is dense in $F^2(\bC)$,
we obtain $D_r^FW_xD_{1/r}^F=W_{x/r}$.
A similar computation shows that $D_r^FW_{iy}D_{1/r}^F=W_{iry}$
for every $y\in\bR$. Hence
\begin{align*}
D_r^FW_{x+iy}D_{1/r}^F
&=e^{-ixy}D_r^FW_xW_{iy}D_{1/r}^F\\
&=e^{-ixy}W_{x/r}W_{iry}\\
&=W_{x/r+iry}.
\end{align*}
\end{rem}

Another interesting property of the operators $D_r^F$ is their interaction with the Fourier transform transported from $L^2(\bR)$. Indeed, consider the unitary Fourier transform on $L^2(\bR)$ given by
\[
\cF^{L^2(\bR)}(f)(p)=\frac{1}{\sqrt{\pi}}\int_{\bR}f(x)e^{-2ixp}\,dx,\qquad p\in\bR,
\]
initially for $f\in L^1(\bR)\cap L^2(\bR)$ and extended to $L^2(\bR)$ by the Plancherel theorem. According to \cite[Theorem~3]{Zhu2019}, the operator
\[
\cF^F=B\cF^{L^2(\bR)}B^*
\]
acts by
\[
(\cF^Ff)(z)=f(-iz),\qquad z\in\bC,\ f\in F^2(\bC).
\]
It follows from \eqref{eq:formula-DrF} (or by direct computation in $L^2(\bR)$) that
\[
(\cF^F)D_r^F(\cF^F)^*=D^F_{1/r}.
\]
Moreover, one has
\[
\cF^F W_z (\cF^F)^*=W_{iz},\qquad z\in\bC.
\]

For $r>0$, we denote the dilation action on functions and operators by $\delta_r$. For a function $f$ on $\bC$ and $A\in\cL(F^2(\bC))$, we set
\[
\delta_r(f)(z)=f(\tau_{1/r}(z)),\qquad
\delta_r(A)=D_r^FAD^F_{1/r}.
\]

\begin{prop}
\label{prop:delta-alpha}
    Let $w\in\bC$ and $r>0$. For every function $f$ on $\bC$ and every $A\in\cL(F^2(\bC))$, we have
    \[
    \delta_r\alpha_w(f)=\alpha_{\tau_r(w)}\delta_r(f)
    \]
    and
    \[
    \delta_r\alpha_w(A)=\alpha_{\tau_r(w)}\delta_r(A).
    \]
\end{prop}
\begin{proof}
    The definitions give
    \[
    \delta_r\alpha_w(f)=
    f(\tau_{1/r}(\cdot)-w)=
    f\bigl(\tau_{1/r}(\cdot-\tau_r(w))\bigr)=
    \alpha_{\tau_r(w)}\delta_r(f).
    \]
    By Lemma~\ref{lem:dilated-Weyl} and the real-linearity of $\tau_r$, we also have
    \[
    \delta_r\alpha_w(A)=\delta_r(W_wAW_{-w})=
    W_{\tau_r(w)}\delta_r(A)W_{-\tau_r(w)}=\alpha_{\tau_r(w)}\delta_r(A).\qedhere
    \]
\end{proof}

\begin{cor}
\label{cor:dilated-convolution}
    Let $r>0$, and suppose that $f*A$ exists as a weak or Bochner integral. Then
    \[
    \delta_r(f*A)=\delta_r(f)*\delta_r(A).
    \]
\end{cor}
\begin{proof}
    By Proposition~\ref{prop:delta-alpha} and the change of variables $w\mapsto\tau_r(w)$, we obtain
    \begin{align*}
    \delta_r(f*A)&=\delta_r\left(\int_{\bC}f(w)\alpha_w(A)\,dw\right)\\
    &=
    \int_{\bC}f(w)\delta_r\alpha_w(A)\,dw\\
    &=
    \int_{\bC}f(w)\alpha_{\tau_r(w)}\delta_r(A)\,dw\\
    &=
    \int_{\bC}\delta_r(f)(w)\alpha_w(\delta_r(A))\,dw\\
    &=
    \delta_r(f)*\delta_r(A).\qedhere
    \end{align*}
\end{proof}

Furthermore, both Fourier transforms commute with dilations.
\begin{prop}
    Let $f\in L^1(\bC)$ and $A\in \cT^1(F^2(\bC))$. For every $r>0$, we have
    \[
    \delta_r(\cF_\sigma(f))=\cF_\sigma(\delta_r(f)),\qquad 
    \delta_r(\cF_W(A))=\cF_W(\delta_r(A)).
    \]
    By duality, analogous expressions hold for distributional Fourier transforms.
\end{prop}
\begin{proof}
    Since $\tau_r$ is symplectic, we have
    \begin{align*}
    \delta_r(\cF_\sigma(f))(\xi)&=
    \frac{1}{\pi}\int_{\bC}f(z)e^{2i\Im(z\overline{\tau_{1/r}(\xi)})}\,dz\\
    &=
    \frac{1}{\pi}\int_{\bC}f(z)e^{2i\Im(\tau_r(z)\overline{\xi})}\,dz\\
    &=
    \frac{1}{\pi}\int_{\bC}f(\tau_{1/r}(z))e^{2i\Im(z\overline{\xi})}\,dz\\
    &
    =\cF_\sigma(\delta_r(f))(\xi).
    \end{align*}
    For operators, one has
    \begin{align*}
    \delta_r(\cF_W(A))(\xi)&=\tr(AW_{\tau_{1/r}(\xi)})
    =
    \tr(A\delta_{1/r}(W_\xi))\\
    &=
    \tr(\delta_r(A)W_\xi)=
    \cF_W(\delta_r(A))(\xi).\qedhere
    \end{align*}
\end{proof}

\section{Toeplitz operators}
\label{sec:Toeplitz}

For $a\in L^\infty(\bC)$, the \emph{Toeplitz operator} $T_a$ with symbol $a$ is the compression of multiplication by $a$ to $F^2(\bC)$, that is,
\[
T_af=P(af),\qquad f\in F^2(\bC).
\]
More generally, given a measurable function $a\colon\bC\to\bC$, one can define $T_af=P(af)$ on a suitable domain contained in $\{f\in F^2(\bC)\colon af\in L^2(\bC,\mu)\}$.

For simplicity, when dealing with unbounded symbols, we will only consider polynomially bounded functions, that is, measurable functions $a\colon\bC\to\bC$ such that for some $C>0$ and $N\in\bN$ we have
\[
|a(z)|\leq C(1+|z|)^N.
\]
Such symbols will be called \emph{admissible}.
In this case, one has
$af\in L^2(\bC,\mu)$ for every $f\in\cS(F^2(\bC))$ and $a$ defines a tempered distribution, so that $\cF_\sigma(a)$ is also tempered.
For such symbols, we take $\cS(F^2(\bC))$ as the domain of $T_a$. This yields a well-defined, generally unbounded operator. Note that $\cS(F^2(\bC))$ is invariant under $D_r^F$ for every $r>0$ and that $\delta_r(a)$ is polynomially bounded for every $r>0$ if $a$ is.

Each Weyl operator is a Toeplitz operator. Indeed,
\[
W_z=T_{g_z},
\]
where
\[
g_z(w)=\operatorname{exp}\left(\frac{|z|^2}{2}+2i\Im(w\overline{z})\right).
\]

We denote by $\cT$ the $C^*$-algebra generated by Toeplitz operators with bounded symbols,
\[
\cT=C^*\left(T_a\colon a\in L^\infty(\bC)\right).
\]
For several characterizations of $\cT$, see \cite{Hagger,BauerFulscheRodriguez}. In particular, Fulsche's QHA approach \cite{Fulsche2020} identifies $\cT$ with the space of operators that are norm continuous under translations,
\[
\cT=\cC_\alpha\coloneqq\{A\in \cL(F^2(\bC))\colon \|\alpha_z(A)-A\|\to 0,\ z\to0 \}.
\]

\begin{cor}
\label{cor:toep-alg-inv-under-delta}
    The Toeplitz algebra is invariant under dilations. For every $r>0$,
    \[
    \delta_r(\cT)=\cT.
    \]
\end{cor}
\begin{proof}
    Let $A\in\cT$. Then, by Proposition~\ref{prop:delta-alpha},
    \[
    \|\alpha_z(\delta_r(A))-\delta_r(A)\|=
    \|\delta_r\alpha_{\tau_{1/r}(z)}(A)-\delta_r(A)\|=
    \|\alpha_{\tau_{1/r}(z)}(A)-A\|\to0,
    \]
    as $z\to 0$, since $\tau_{1/r}$ is continuous. Thus $\delta_r(A)\in\cT$. Applying the same argument to $1/r$ gives the reverse inclusion.
\end{proof}

Since dilations preserve the Toeplitz algebra, it is natural to ask whether $\delta_r(T_a)$ is itself a Toeplitz operator and, in particular, whether its symbol can be taken to be $\delta_r(a)$. This is the case for translations, for which $\alpha_w(T_a)=T_{\alpha_w(a)}$.

To address this question, we use the QHA representation of Toeplitz operators \cite{Fulsche2020}. For $a\in L^\infty(\bC)$, we have
\[
T_a=\frac{1}{\pi}a*(1\otimes 1),
\]
where the integral converges in the weak operator topology.
For an admissible symbol $a$, the same identity holds in the weak sense when tested against elements of $\cS(F^2(\bC))$.

\begin{lem}
\label{lem:dilated-Toeplitz}
    Let $a$ be an admissible, possibly unbounded, symbol and $r>0$. Then
    \[
    \delta_r(T_a)=\frac{1}{\pi}\delta_r(a)*(h_r\otimes h_r),
    \]
    where
    \[
    h_r(z)\coloneqq
    \sqrt{\beta(r)}e^{\alpha(r)z^2},\qquad z\in\bC.
    \]
\end{lem}
\begin{proof}
By Corollary~\ref{cor:dilated-convolution}, it suffices to note that $\delta_r(1\otimes 1)=D_r^F(1)\otimes D_r^F(1)=h_r\otimes h_r$.
Lemma~\ref{lem:dilated-kernel} with $w=0$ gives the formula for $h_r=D_r^F(1)$.
\end{proof}

\begin{thm}
\label{thm:characterizacion-delta(Ta)=Tdelta(a)}
    Let $a$ be an admissible, possibly unbounded, symbol and $r\in (0,\infty)\setminus\{1\}$. Then the following conditions are equivalent:
    \begin{enumerate}
        \item $\delta_r(T_a)=T_{\delta_r(a)}$.
        \item The symbol $a$ solves the wave equation
        \[
        \frac{\partial^2a}{\partial x^2}-\frac{1}{r^2}\frac{\partial^2a}{\partial y^2}=0
        \]
        in the distributional sense.
    \end{enumerate}
\end{thm}
\begin{proof}
    By Corollary~\ref{cor:dilated-convolution}, the condition $\delta_r(T_a)=T_{\delta_r(a)}$ is equivalent to 
    \[
    \delta_r(a)*\delta_r(1\otimes 1)=\delta_r(a)*(1\otimes 1),
    \]
    which, upon taking Fourier transforms, is equivalent to
    \[
    \cF_\sigma(\delta_r(a))\cF_W(\delta_r(1\otimes1))=\cF_\sigma(\delta_r(a))\cF_W(1\otimes 1).
    \]
    Since $\cF_W(1\otimes 1)(z)=e^{-\frac{|z|^2}{2}}$, we get
    \[
    e^{-\frac{|\tau_{1/r}(z)|^2}{2}}\cF_\sigma(a)(\tau_{1/r}(z))=e^{-\frac{|z|^2}{2}}\cF_\sigma(a)(\tau_{1/r}(z)),
    \]
    where the product is in the sense of distributions. Applying $\delta_{1/r}$ to both sides, we obtain
    \[
    (e^{-\frac{|z|^2}{2}}-e^{-\frac{|\tau_r(z)|^2}{2}})\cF_\sigma(a)(z)=0.
    \]
    By the elementary identity
    \[
    e^{-A}-e^{-B}=(B-A)\int_0^1e^{t(B-A)-B}\,dt,
    \]
    we can write
    \[
    e^{-\frac{|z|^2}{2}}-e^{-\frac{|\tau_r(z)|^2}{2}}=\frac{1}{2}h\left(\frac{|z|^2}{2},\frac{|\tau_r(z)|^2}{2}\right)(|\tau_r(z)|^2-|z|^2),
    \]
    for some smooth, nowhere vanishing function $h$. Thus, in $\cD'(\bC)$, we may divide by the smooth nonvanishing factor to obtain $(|z|^2-|\tau_r(z)|^2)\cF_\sigma(a)=0$.
    Therefore, writing $z=x+iy$ and using \eqref{eq:Fourier-derivations}, one has
    \begin{align*}
    (|z|^2-|\tau_r(z)|^2)\cF_\sigma(a)(z)&=
    \left(\left(1-\frac{1}{r^2}\right)x^2+(1-r^2)y^2\right)\cF_\sigma(a)(z)\\
    &
    =
    (1-r^2)
    \left(-\frac{1}{r^2}x^2+y^2\right)
    \cF_\sigma(a)(z)\\
    &=
    \frac{1-r^2}{4}
    \cF_\sigma\left(\frac{1}{r^2}\partial_y^2(a)-\partial_x^2(a)\right)(z).
    \end{align*}
    Thus, by the injectivity of the Fourier transform, we conclude
    \[
    \frac{\partial^2a}{\partial x^2}-\frac{1}{r^2}\frac{\partial^2a}{\partial y^2}=0.
    \] All the preceding steps are reversible, which proves the converse.
\end{proof}

\begin{cor}
    Let $a\in L^\infty(\bC)$ and $r\in (0,\infty)\setminus\{1\}$. Then $\delta_r(T_a)=T_{\delta_r(a)}$ if and only if there are functions $f,g\in L^\infty(\bR)$ such that
    \[
    a(x+iy)=f(x+ry)+g(x-ry)\quad\text{for almost every }(x,y)\in\bR^2.
    \]
\end{cor}
\begin{proof}
    This follows from the previous theorem and d'Alembert's formula for the wave equation.
\end{proof}

\begin{ex}
    Let $r\in (0,\infty)\setminus\{1\}$. The above corollary implies that
    \[
    \delta_r(T_a)=T_{\delta_r(a)}
    \]
    for symbols such as
    \[
    a(x+iy)=e^{i(x\pm ry)},\quad a(x+iy)=\chi_{[0,\infty)}(x+ry).
    \]
\end{ex}

\begin{cor}
\label{cor:constant-rigidity-delta(T)=T_delta}
    Let $a$ be an admissible, possibly unbounded, symbol. Then the following conditions are equivalent:
    \begin{enumerate}
        \item One has
        \[
        \delta_r(T_a)=T_{\delta_r(a)},
        \]
        for two distinct values of $r\in (0,\infty)\setminus\{1\}$.

        \item One has 
        \[
        \delta_r(T_a)=T_{\delta_r(a)},
        \]
        for every $r\in (0,\infty)\setminus\{1\}$.
        \item The symbol $a$ agrees almost everywhere with a polynomial of the form
    \[
    a(x+iy)=c_0+c_1x+c_2y+c_3xy,
    \]
    for some $c_0,c_1,c_2,c_3\in\bC$.
    In particular, if $a\in L^\infty(\bC)$, then necessarily $a$ is constant a.e.
    \end{enumerate}
    
\end{cor}
\begin{proof}
    Sufficiency is immediate from the second condition in Theorem~\ref{thm:characterizacion-delta(Ta)=Tdelta(a)}. Conversely, let $r_1,r_2\in(0,\infty)\setminus\{1\}$ be distinct and suppose that $\delta_{r_i}(T_a)=T_{\delta_{r_i}(a)}$, $i=1,2$.
    By Theorem~\ref{thm:characterizacion-delta(Ta)=Tdelta(a)}, $a$ satisfies the following equations in the distributional sense:
    \[
    r_i^2\partial_x^2(a)=\partial_y^2(a),\qquad i=1,2.
    \]
    Since $r_1^2\ne r_2^2$, it follows that
    \[
    \partial_x^2(a)=\partial_y^2(a)=0,
    \]
    whence $a$ has the desired form almost everywhere.
\end{proof}

We now relax the requirement on the symbol and ask when $\delta_r(T_a)=T_b$. For simplicity, we consider the case $a,b\in L^\infty(\bC)$.

Fix $r>0$. For $a,b\in L^\infty(\bC)$, the identity $\delta_r(T_a)=T_b$ is equivalent to
\[
\delta_r(a)*\delta_r(1\otimes 1)=b*(1\otimes 1).
\]
Taking Fourier transforms on both sides yields
\[
\cF_\sigma(\delta_r(a))\cF_W(\delta_r(1\otimes 1))=\cF_\sigma(b)\cF_W(1\otimes 1).
\]
Since $\cF_W(1\otimes 1)(z)=
e^{-|z|^2/2}$, one has
\[
\cF_W(\delta_r(1\otimes 1))(z)=\delta_r(\cF_W(1\otimes 1))(z)=e^{-\frac{|\tau_{1/r}(z)|^2}{2}}.
\]
Hence, we get the formal relation
\[
\cF_\sigma(b)=\Psi_r\cdot\,\delta_r(\cF_\sigma(a)),\qquad
\Psi_r(z)=\exp\left(\frac{|z|^2-|\tau_{1/r}(z)|^2}{2}\right).
\]
Since $\Psi_r$ is smooth, the product on the right-hand side is well defined in $\cD'(\bC)$, but it need not be tempered. We obtain the following criterion.
\begin{thm}
\label{thm:delta(T_a)=T_b}
    Let $a\in L^\infty(\bC)$ and $r>0$. Then $\delta_r(T_a)=T_b$ for some $b\in L^\infty(\bC)$ if and only if $\Psi_r\,\delta_r(\cF_\sigma(a))$ is tempered and its inverse symplectic Fourier transform belongs to $L^\infty(\bC)$. In this case the symbol is unique up to equality almost everywhere and is given by
    \[
    b=\cF_\sigma^{-1}\bigl(\Psi_r\,\delta_r(\cF_\sigma(a))\bigr).
    \]
\end{thm}
\begin{proof}
Necessity and uniqueness follow from the preceding calculation. Conversely, multiplying the identity for $\cF_\sigma(b)$ by $e^{-|z|^2/2}$ gives equality of the Fourier--Weyl transforms of $T_b$ and $\delta_r(T_a)$ in $\cS'(\bC)$. Injectivity gives the result.
\end{proof}

As before, writing $z=x+iy$, we have
\[
|z|^2-|\tau_{1/r}(z)|^2=(1-r^2)x^2+(1-r^{-2})y^2.
\]
For $r\ne1$, $\Psi_r$ grows exponentially along one coordinate axis and decays along the other. The following example illustrates the effect of this growth.

\begin{ex}
    Let $a(z)=e^{-s|z|^2}$ with $s>0$. Writing $w=u+iv$ and $z=x+iy$, we obtain
    \begin{align*}
    \cF_\sigma(a)(z)
    &=\frac{1}{\pi}\int_{\bR}e^{-su^2-2iuy}\,du
      \int_{\bR}e^{-sv^2+2ivx}\,dv\\
    &=\frac{1}{s}e^{-(x^2+y^2)/s}.
    \end{align*}
    Since $\tau_{1/r}(z)=rx+iy/r$, it follows that
    \begin{align*}
    \bigl(\Psi_r\,\delta_r(\cF_\sigma(a))\bigr)(z)
    &=\frac{1}{s}\exp\left(\frac{x^2+y^2}{2}
    -\left(\frac12+\frac1s\right)(r^2x^2+r^{-2}y^2)\right)\\
    &=\frac{1}{s}e^{-A_rx^2-B_ry^2},
    \end{align*}
    where
    \[
    A_r=\frac{(s+2)r^2-s}{2s},\qquad
    B_r=\frac{(s+2)r^{-2}-s}{2s}.
    \]
    The product is tempered precisely when $A_r,B_r\geq0$, or equivalently,
    \[
    \sqrt{\frac{s}{s+2}}\leq r\leq\sqrt{\frac{s+2}{s}}.
    \]
    Indeed, in this range it is bounded. If either coefficient is negative, pairing the product with translates of a fixed nonzero, nonnegative test function of compact support along the corresponding axis gives growth faster than any polynomial.

    In the interior of this interval, Fourier inversion gives
    \begin{align*}
    b(u+iv)
    &=\frac{1}{\pi s}\int_{\bR}e^{-A_rx^2-2ivx}\,dx
      \int_{\bR}e^{-B_ry^2+2iuy}\,dy\\
    &=\frac{1}{s\sqrt{A_rB_r}}
      \exp\left(-\frac{u^2}{B_r}-\frac{v^2}{A_r}\right).
    \end{align*}
    In particular, $b=a$ when $r=1$.

    At the endpoints, using $\int_{\bR}e^{-2itx}\,dx=\pi\delta_0(t)$ in $\cS'(\bR)$, we obtain
    \[
    \cF_\sigma^{-1}\bigl(\Psi_r\,\delta_r(\cF_\sigma(a))\bigr)
    =
    \begin{cases}
    \dfrac{\sqrt{\pi}}{s\sqrt{B_r}}e^{-u^2/B_r}\delta_0(v),
      & A_r=0,\\[6pt]
    \dfrac{\sqrt{\pi}}{s\sqrt{A_r}}e^{-v^2/A_r}\delta_0(u),
      & B_r=0.
    \end{cases}
    \]
    Neither distribution is represented by a bounded function. Thus, by Theorem~\ref{thm:delta(T_a)=T_b}, $\delta_r(T_a)$ admits a bounded Toeplitz symbol if and only if
    \[
    \sqrt{\frac{s}{s+2}}<r<\sqrt{\frac{s+2}{s}}.
    \]
\end{ex}

\section{Dilation-continuous operators}
\label{sec:continuity-spaces}

We next ask which operators have norm-continuous orbits under $\delta_r$.
Consider the set
\[
\cC_\delta=\{A\in \cL(F^2(\bC))\colon \|\delta_r(A)-A\|\to 0,\quad r\to1\}.
\]
It follows directly from the definition that $\cC_\delta$ is a closed subspace of $\cL(F^2(\bC))$. In fact, it is a $C^*$-algebra.

By the strong continuity of the representation $r\mapsto D_r^F$, we have
\[
\|(1\otimes 1)-(h_r\otimes h_r)\|_{\operatorname{op}}
\leq 2\|h_r-1\|
=
2\|D_r^F(1)-1\|\to0,
\]
as $r\to 1$. Thus $1\otimes 1\in \cC_\delta$.

We first give a necessary condition for dilation continuity. We will see later that this condition is not sufficient.
\begin{prop}
\label{prop:Cdelta-implies-delta(Ber)toBer}
    Let $A\in\cC_\delta$. Then $\|\delta_r(\widetilde{A})-\widetilde{A}\|_\infty\to0$ as $r\to 1$.
\end{prop}
\begin{proof}
    Since $D_r^F$ commutes with $U$, Proposition~\ref{prop:delta-alpha} and invariance of the trace under unitary conjugation give
    \[
    \delta_r(\widetilde{A})=
    \delta_r(1\otimes 1)*\delta_r(A)
    =
    (h_r\otimes h_r)*\delta_r(A).
    \]
    Thus
    \[
    \|\delta_r(\widetilde{A})-\widetilde{A}\|_\infty
    \leq
    \|h_r\otimes h_r-1\otimes 1\|_{\cT^1}\|A\|+\|\delta_r(A)-A\|\to0
    \]
    as $r\to 1$, since $\|h_r\otimes h_r-1\otimes 1\|_{\cT^1}\le 2\|h_r-1\|$.
\end{proof}

\begin{prop}
    The space $\cC_\delta\cap\cC_\alpha$ is translation invariant, that is, $\alpha_z(\cC_\delta\cap\cC_\alpha)=\cC_\delta\cap\cC_\alpha$ for all $z\in\bC$.

    Furthermore, $\cC_\delta\cap\cC_\alpha$ is the largest $\alpha$-invariant space contained in $\cC_\delta$.
\end{prop}
\begin{proof}
    Let $A\in \cC_\delta\cap\cC_\alpha$ and $z\in \bC$. To see that $\alpha_z(A)\in\cC_\alpha$, note that
    \[
    \|\alpha_w(\alpha_z(A))-\alpha_z(A)\|=
    \|W_z\alpha_w(A)W_{-z}-W_zAW_{-z}\|=\|\alpha_w(A)-A\|\to0,
    \]
    as $w\to0$.

    On the other hand,
    \begin{align*}
    \|\delta_r(\alpha_z(A))-\alpha_z(A)\|
    &=
    \|\alpha_{\tau_r(z)}\delta_r(A)-\alpha_z(A)\|\\
    &\leq
    \|\alpha_{\tau_r(z)}\delta_r(A)-\alpha_{\tau_r(z)}(A)\|+\|\alpha_{\tau_r(z)}(A)-\alpha_z(A)\|\\
    &=
    \|\delta_r(A)-A\|+\|\alpha_{\tau_r(z)}(A)-\alpha_z(A)\|.
    \end{align*}
    Since $A\in\cC_\delta\cap\cC_\alpha$ and $|\tau_r(z)-z|\to0$ as $r\to 1$, it follows that
    \[
    \|\delta_r(\alpha_z(A))-\alpha_z(A)\|\to0.
    \]

    To prove maximality, let $C$ be an $\alpha$-invariant subspace of $\cC_\delta$ and let $A\in C$.
    Then, for $x\in\bR\setminus\{0\}$, one has $\alpha_x(A)\in\cC_\delta$ and thus, by Proposition~\ref{prop:delta-alpha},
    \begin{align*}
        \|\alpha_{x/r}(A)-\alpha_x(A)\|&
        \leq
        \|\alpha_{x/r}(A)-\alpha_{x/r}(\delta_r(A))\|+\|\alpha_{x/r}(\delta_r(A))-\alpha_x(A)\|\\
        &=
        \|A-\delta_r(A)\|+\|\delta_r(\alpha_x(A))-\alpha_x(A)\|\to0,
    \end{align*}
    as $r\to 1$. This shows that $\|\alpha_t(A)-\alpha_x(A)\|\to0$ as $t\to x$.
    Since $\|\alpha_t(A)-\alpha_x(A)\|=\|\alpha_{t-x}(A)-A\|$, this gives continuity at the origin along the real axis. The same argument applies to the imaginary axis. The triangle inequality then gives $\|\alpha_z(A)-A\|\to0$ as $z\to0$, so $A\in\cC_\alpha$.
\end{proof}
By the correspondence theorem for the Fock space \cite{Fulsche2020,FulscheRodriguez}, there is a unique corresponding closed translation-invariant subspace $\cD_{\cC_\delta\cap\cC_\alpha}$ of $\operatorname{BUC}(\bC)$ such that, for $A\in\cC_\alpha$,
\[
A\in \cC_\delta\cap\cC_\alpha \iff \widetilde{A}\in \cD_{\cC_\delta\cap\cC_\alpha}.
\]
Similarly, for $a\in\operatorname{BUC}(\bC)$, we have
\[
a\in \cD_{\cC_\delta\cap\cC_\alpha}\iff T_a\in \cC_\delta\cap\cC_\alpha.
\]
The following identification can be deduced from \cite[Corollary~4.3]{Werner1984}. We give an explicit proof in the Fock space setting.
\begin{prop}
    We have
    \[
    \cD_{\cC_\delta\cap\cC_\alpha}
    =
    \{a\in\operatorname{BUC}(\bC)\colon \|\delta_r(a)-a\|_\infty\to 0,\quad r\to 1\}.
    \]
\end{prop}
\begin{proof}
    Write
    \[
    D=\{a\in\operatorname{BUC}(\bC)\colon \|\delta_r(a)-a\|_\infty\to 0,\quad r\to 1\}.
    \]
    If $A\in \cC_\delta\cap \cC_\alpha$, then $\widetilde{A}=(1\otimes 1)*A\in\operatorname{BUC}(\bC)$, and the covariance of convolution gives
    \[
    \|\delta_r(\widetilde{A})-\widetilde{A}\|_\infty
    =
    \|(h_r\otimes h_r)*\delta_r(A)-(1\otimes 1)*A\|_\infty\to 0,\quad r\to 1.
    \]
    Hence $\widetilde{A}\in D$. Since $D$ is closed in the uniform norm and the Berezin transforms of operators in $\cC_\delta\cap\cC_\alpha$ are dense in the corresponding space by the correspondence theorem, we obtain $\cD_{\cC_\delta\cap\cC_\alpha}\subseteq D$.

    Conversely, let $a\in D$ and consider $T_a=\frac{1}{\pi}a*(1\otimes 1)$. Writing $P_r=h_r\otimes h_r$, we apply Lemma~\ref{lem:dilated-Toeplitz} and the estimate $\|f*Q\|\leq\pi\|f\|_\infty\|Q\|_{\cT^1}$ to obtain
    \begin{align*}
    \|\delta_r(T_a)-T_a\|
    &=\frac1\pi\|\delta_r(a)*P_r-a*P_1\|\\
    &\leq\frac1\pi\bigl(\|(\delta_r(a)-a)*P_r\|+\|a*(P_r-P_1)\|\bigr)\\
    &\leq\|\delta_r(a)-a\|_\infty+\|a\|_\infty\|P_r-P_1\|_{\cT^1}\to0
    \end{align*}
    as $r\to1$. Since $T_a\in\cC_\alpha$, we conclude that $T_a\in\cC_\delta\cap\cC_\alpha$. Thus $D\subseteq\cD_{\cC_\delta\cap\cC_\alpha}$.
\end{proof}

\begin{cor}
    The space of compact operators $\cK(F^2(\bC))$ is strictly contained in $\cC_\delta\cap\cC_\alpha$.
\end{cor}
\begin{proof}
    Let $A\in \cK(F^2(\bC))$. Since $\cK(F^2(\bC))\subset\cC_\alpha$, it suffices to show that $\delta_r(\widetilde{A})\to \widetilde{A}$ uniformly as $r\to1$. Compactness implies that $\widetilde{A}(z)\to0$ as $|z|\to\infty$ (see, e.g., \cite{BauerFulscheRodriguez}).

    Given $\varepsilon>0$, choose $R>0$ such that $|\widetilde{A}(z)|<\varepsilon/2$ for $|z|>R$. By uniform continuity, choose $\delta>0$ such that $|z-w|<\delta$ implies $|\widetilde{A}(z)-\widetilde{A}(w)|<\varepsilon$.

    Set $R'=2R$. For $1/2<r<2$ and $|z|>R'$, we have $|\tau_{1/r}(z)|>R$ and hence $|\widetilde{A}(z)-\delta_r(\widetilde{A})(z)|<\varepsilon$.
    For $r$ sufficiently close to $1$, $|z|\leq R'$ implies $|z-\tau_{1/r}(z)|<\delta$, so $|\widetilde{A}(z)-\delta_r(\widetilde{A})(z)|
    < \varepsilon$.

    The inclusion is strict since $I\in \cC_\delta\cap\cC_\alpha$.
\end{proof}

It is interesting to note that neither of the algebras $\cC_\delta$ and $\cC_\alpha$ is contained in the other.

For example, $W_w\in\cT$ for every $w\in\bC$, whereas $W_w\notin\cC_\delta$ for $w\ne0$. Indeed, if $w\ne0$ and $r\ne1$, then
\[
\|\delta_r(W_w)-W_w\|=\|W_{\tau_r(w)}-W_w\|=2.
\]
Conversely, the parity operator belongs to $\cC_\delta\setminus\cC_\alpha$. By \eqref{eq:formula-DrF},
$\delta_r(U)=U$ for every $r>0$, so $U\in\cC_\delta$. However, for $z\ne0$,
\[
\|\alpha_z(U)-U\|=\|W_{2z}-I\|=2.
\]
Moreover, while the Toeplitz algebra $\cC_\alpha$ is invariant under dilations by Corollary~\ref{cor:toep-alg-inv-under-delta}, the parity operator shows that $\cC_\delta$ is not invariant under translations.
Indeed, $U\in\cC_\delta$, but for $z\ne0$ and $r\ne1$ we have
\[
\|\delta_r(\alpha_z(U))-\alpha_z(U)\|
=
\|\alpha_{\tau_r(z)}(\delta_r(U))-\alpha_z(U)\|
=
\|W_{2\tau_r(z)}-W_{2z}\|=2,
\]
whence $\alpha_z(U)\notin\cC_\delta$.

This last example also implies that the limit in Proposition~\ref{prop:Cdelta-implies-delta(Ber)toBer} is not sufficient for membership in $\cC_\delta$.
Indeed, one has $\widetilde{U}(w)=e^{-2|w|^2}$. Thus, for $z\neq0$, we have
\begin{align*}
    \delta_r\bigg(\widetilde{\alpha_z(U)}\bigg)(w)&=\widetilde{\alpha_z(U)}(\tau_{1/r}(w))\\
    &=
    \widetilde{U}(\tau_{1/r}(w)-z)\\
    &=
    e^{-2|\tau_{1/r}(w)-z|^2}.
\end{align*}
Therefore $\|\delta_r(\widetilde{\alpha_z(U)})-\widetilde{\alpha_z(U)}\|_\infty\to 0$ as $r\to 1$, but, as shown above, $\alpha_z(U)\notin\cC_\delta$.

Further nontrivial examples of operators in $\cC_\delta\setminus\cC_\alpha$ arise from multiplication operators.
Recall that an operator $A\in \cL(F^2(\bC))$ is called \emph{vertical} if $\alpha_{x}(A)=A$ for all $x\in\bR$ and \emph{horizontal} if $\alpha_{iy}(A)=A$ for all $y\in\bR$. Note that an operator $A$ is vertical if and only if $\cF^FA(\cF^F)^*$ is horizontal.
Write
\[
\cV=\{A\in \cL(F^2(\bC))\colon A\text{ is vertical}\},
\]
\[
\cH=\{A\in \cL(F^2(\bC))\colon A\text{ is horizontal}\}.
\]

The horizontal operators form a commutative von Neumann algebra. For related results on horizontal and vertical operators, see \cite{EsmeralVasilevski,FulscheRodriguez,BauerFulscheRodriguez}.
Let $M_\psi$ denote multiplication by $\psi\in L^\infty(\bR)$ on $L^2(\bR)$. By \eqref{eq:Weyl-Bargmann-picture}, $B^*AB$ commutes with all modulations precisely when $A$ is horizontal. Since the commutant of the modulations consists of the multiplication operators, we have
\[
\cH=\{BM_\psi B^*\colon \psi\in L^\infty(\bR)\},\qquad
\cV=(\cF^F)^*\cH\cF^F.
\]
Note that if $A\in \cV$, then by Proposition~\ref{prop:delta-alpha}
\[
\alpha_x(\delta_r(A))=\delta_{r}\alpha_{\tau_{1/r}(x)}(A)=\delta_r(A).
\]
Therefore, $\delta_r(\cV)=\cV$.
Since $\cF^F D_r^F (\cF^F)^*=D_{1/r}^F$, we also have $\delta_r(\cH)=\cH$.

Moreover, one has
\[
\alpha_z(BM_\psi B^*)=BM_{\psi(\cdot-\Re(z))} B^*,
\]
so $BM_\psi B^*\in\cC_\alpha$ if and only if $\psi$ has a uniformly continuous representative.

\begin{lem}
    Let $r>0$ and $\psi\in L^\infty(\bR)$. Then $D_rM_\psi D_r^*=M_{\psi(r\cdot)}$.
\end{lem}
\begin{proof}
    Indeed,
    \[
    (D_rM_\psi D_r^*f)(x)
    =
    \sqrt{r}(\psi D_r^*f)(rx)
    =
    \psi(rx)f(x).\qedhere
    \]
\end{proof}

\begin{cor}
    Let $\psi\in L^\infty(\bR)$. Then $BM_\psi B^*\in\cC_\delta$ if and only if
    \[
    \|\psi(r\cdot)-\psi\|_\infty\to 0,\qquad r\to 1.
    \]
\end{cor}

\begin{ex}
    Consider $\psi(x)=|x|^i=e^{i\log|x|}$ for $x\ne0$, with $\psi(0)=0$. Then
    \[
    \psi(rx)-\psi(x)=(e^{i\log r}-1)e^{i\log|x|},\qquad x\ne0.
    \]
    Thus $BM_\psi B^*\in \cC_\delta$.
    However, $\psi$ has no limit at the origin and hence has no continuous representative. Thus $BM_\psi B^*\notin\cC_\alpha$.
\end{ex}

We summarize the preceding results in our last theorem.
\begin{thm}
\label{thm:relations-Calpha-Cdelta}
    Let 
    \[
    \cC_\delta=\{A\in \cL(F^2(\bC))\colon \|\delta_r(A)-A\|\to 0,\quad r\to1\}
\]
and
\[
\cC_\alpha=\{A\in \cL(F^2(\bC))\colon \|\alpha_z(A)-A\|\to 0,\quad z\to0\}.
\]
Then the following hold:
\begin{enumerate}
    \item $\delta_r(\cC_\alpha)=\cC_\alpha$ for all $r>0$ but $\alpha_z(\cC_\delta)\neq \cC_\delta$ unless $z=0$. The largest $\alpha$-invariant subspace in $\cC_\delta$ is $\cC_\alpha\cap\cC_\delta$.

    \item 
    $\cC_\delta\cap \cC_\alpha$ is characterized by
    \[
    \cC_\delta\cap\cC_\alpha=\{A\in\cC_\alpha\colon \|\delta_r(\widetilde{A})-\widetilde{A}\|_\infty\to0,\quad r\to 1\}.
    \]

    \item One has
    \[
    \cK(F^2(\bC))\subsetneq \cC_\delta\cap\cC_\alpha.
    \]

    \item One has
    \[
    \cC_\delta\setminus \cC_\alpha\neq\emptyset,
    \qquad
    \cC_\alpha\setminus \cC_\delta\neq\emptyset.
    \]
\end{enumerate}
\end{thm}

\begin{rem}
Vertical operators admit an explicit representation in terms of singular integral operators \cite{Zhu2015,CaoLiShenWickYan2020,BaisNaidu,BauerFulscheRodriguez}.
For $\varphi\in F^2(\bC)$, consider the singular integral operator formally defined by
\[
(S_\varphi f)(z)=\int_{\bC}f(w)e^{z\overline{w}}\varphi(z-\overline{w})\,d\mu(w).
\]
It was shown in \cite{CaoLiShenWickYan2020} that $S_\varphi$ is bounded if and only if there is some $m\in L^\infty(\bR)$ such that
\[
\varphi(z)=\varphi_m(z)=\left(\frac{2}{\pi}\right)^{1/2}\int_{\bR}m(x)e^{-2(x-\frac{i}{2}z)^2}\,dx.
\]
Given such an $m\in L^\infty(\bR)$, the authors in \cite{BauerFulscheRodriguez} showed that
\[
S_{\varphi_m}=(\cF^F)^*BM_mB^*\cF^F.
\]
As a consequence,
\[
\cV=\{S_\varphi\colon \varphi\in F^2(\bC)\text{ and }S_\varphi\text{ is bounded}\}.
\]
Since $\cF^F D_r^F(\cF^F)^*=D_{1/r}^F$, the formula for dilations of multiplication operators gives
\[
D_r^F S_{\varphi_m}D_{1/r}^F
=(\cF^F)^*BM_{m(\cdot/r)}B^*\cF^F
=S_{\varphi_{m(\cdot/r)}}.
\]
\end{rem}

\section*{Acknowledgments}
This work was partially supported by the Secretaría de Ciencia,
Humanidades, Tecnología e Innovación (Secihti) through the
\emph{Estancias Posdoctorales por México} program.

\bigskip
\noindent
\begin{minipage}{\linewidth}
\textsc{Miguel Angel Rodriguez Rodriguez}\\
Escuela Superior de Física y Matemáticas\\
Instituto Politécnico Nacional, Ciudad de México, México\\
\textit{E-mail:} \href{mailto:miguel.esfm@gmail.com}{\nolinkurl{miguel.esfm@gmail.com}}\\
\textit{ORCID:} \url{https://orcid.org/0000-0002-5124-8271}
\end{minipage}


\begin{thebibliography}{99}

\bibitem{AlpayEtAl2022}
D.~Alpay, F.~Colombo, K.~Diki, and I.~Sabadini,
\newblock \href{https://doi.org/10.1063/5.0060342}{An approach to the Gaussian RBF kernels via Fock spaces},
\newblock \emph{J. Math. Phys.} \textbf{63} (2022), no.~11, 113506.

\bibitem{BaisNaidu}
S.~R.~Bais and D.~Venku Naidu,
\newblock \href{https://doi.org/10.1007/s11868-023-00506-w}{$\mathcal L$-invariant and radial singular integral operators on the Fock space},
\newblock \emph{J. Pseudo-Differ. Oper. Appl.} \textbf{14} (2023), no.~1, Art.~11.

\bibitem{Bargmann1961}
V.~Bargmann,
\newblock \href{https://doi.org/10.1002/cpa.3160140303}{On a Hilbert space of analytic functions and an associated integral transform. Part I},
\newblock \emph{Comm. Pure Appl. Math.} \textbf{14} (1961), no.~3, 187--214.

\bibitem{BauerFulscheRodriguez}
W.~Bauer, R.~Fulsche, and M.~A.~Rodriguez Rodriguez,
\newblock \href{https://doi.org/10.1007/978-3-031-90240-6_5}{Operators in the Fock-Toeplitz algebra},
\newblock in \emph{Recent Developments in Spectral and Approximation Theory},
Trends in Mathematics, Birkh\"auser, Cham, 2025, pp.~69--110.

\bibitem{BauerLuijkStottmeisterWerner2023}
W.~Bauer, L.~van Luijk, A.~Stottmeister, and R.~F.~Werner,
\newblock \href{https://doi.org/10.1016/j.jfa.2022.109778}{Self-adjointness of Toeplitz operators on the Segal-Bargmann space},
\newblock \emph{J. Funct. Anal.} \textbf{284} (2023), no.~4, 109778.

\bibitem{BergerCoburn1986}
C.~A.~Berger and L.~A.~Coburn,
\newblock \href{https://doi.org/10.1016/0022-1236(86)90099-6}{Toeplitz operators and quantum mechanics},
\newblock \emph{J. Funct. Anal.} \textbf{68} (1986), no.~3, 273--299.

\bibitem{CaoLiShenWickYan2020}
G.~Cao, J.~Li, M.~Shen, B.~D.~Wick, and L.~Yan,
\newblock \href{https://doi.org/10.1016/j.aim.2020.107001}{A boundedness criterion for singular integral operators of convolution type on the Fock space},
\newblock \emph{Adv. Math.} \textbf{363} (2020), 107001.

\bibitem{DongZhu2024}
X.~Dong and K.~Zhu,
\newblock \href{https://doi.org/10.1007/s00209-024-03463-2}{Canonical integral operators on the Fock space},
\newblock \emph{Math. Z.} \textbf{306} (2024), no.~4, Art.~64.

\bibitem{EsmeralVasilevski}
K.~Esmeral and N.~Vasilevski,
\newblock \href{https://doi.org/10.1007/s40590-016-0110-1}{$C^*$-algebra generated by horizontal Toeplitz operators on the Fock space},
\newblock \emph{Bol. Soc. Mat. Mex.} (3) \textbf{22} (2016), no.~2, 567--582.

\bibitem{Fulsche2020}
R.~Fulsche,
\newblock \href{https://doi.org/10.1016/j.jfa.2020.108661}{Correspondence theory on $p$-Fock spaces with applications to Toeplitz algebras},
\newblock \emph{J. Funct. Anal.} \textbf{279} (2020), no.~7, 108661.

\bibitem{Fulsche2026}
R.~Fulsche,
\newblock \href{https://doi.org/10.1007/s00020-026-02866-6}{Rotationally-continuous operators on the Fock space},
\newblock \emph{Integral Equations Operator Theory} \textbf{98} (2026), no.~4, Art.~41.

\bibitem{FulscheRodriguez}
R.~Fulsche and M.~A.~Rodriguez Rodriguez,
\newblock \href{https://doi.org/10.7900/jot.2023jul28.2434}{Commutative $G$-invariant Toeplitz $C^*$-algebras on the Fock space and their Gelfand theory through quantum harmonic analysis},
\newblock \emph{J. Operator Theory} \textbf{93} (2025), no.~2, 593--620.


\bibitem{Hagger}
R.~Hagger,
\newblock \href{https://doi.org/10.7900/jot.2020feb06.2268}{Essential commutants and characterizations of the Toeplitz algebra},
\newblock \emph{J. Operator Theory} \textbf{86} (2021), no.~1, 125--143.

\bibitem{KeylKiukasWerner}
M.~Keyl, J.~Kiukas, and R.~F.~Werner,
\newblock \href{https://doi.org/10.1142/S0129055X16300016}{Schwartz operators},
\newblock \emph{Rev. Math. Phys.} \textbf{28} (2016), 1630001.

\bibitem{Werner1984}
R.~Werner,
\newblock \href{https://doi.org/10.1063/1.526310}{Quantum harmonic analysis on phase space},
\newblock \emph{J. Math. Phys.} \textbf{25} (1984), no.~5, 1404--1411.

\bibitem{Zhu2012}
K.~Zhu,
\newblock \emph{Analysis on Fock Spaces},
\newblock Graduate Texts in Mathematics, Vol.~263,
Springer, New York, 2012.

\bibitem{Zhu2015}
K.~Zhu,
\newblock \href{https://doi.org/10.1007/s00020-015-2222-9}{Singular integral operators on the Fock space},
\newblock \emph{Integral Equations Operator Theory} \textbf{81} (2015), no.~4, 451--454.

\bibitem{Zhu2019}
K.~Zhu,
\newblock \href{https://arxiv.org/abs/1506.06326}{Towards a dictionary for the Bargmann transform},
\newblock in \emph{Handbook of Analytic Operator Theory} (K.~Zhu, ed.),
CRC Press, Boca Raton, FL, 2019, pp.~319--349.

\end{thebibliography}
\end{document}